\documentclass[pdflatex,sn-mathphys-num]{sn-jnl}

\usepackage{graphicx}
\usepackage{multirow}
\usepackage{amsmath,amssymb,amsfonts}
\usepackage{amsthm}
\usepackage{mathrsfs}
\usepackage[title]{appendix}
\usepackage{xcolor}
\usepackage{textcomp}
\usepackage{manyfoot}
\usepackage{booktabs}
\usepackage{algorithm}
\usepackage{algorithmicx}
\usepackage{algpseudocode}
\usepackage{listings}
\usepackage[utf8]{inputenc}
\usepackage{array,mathtools}
\usepackage{enumitem}
\usepackage[capitalize,nameinlink]{cleveref}

\theoremstyle{thmstyleone}
\newtheorem{theorem}{Theorem}
\newtheorem{proposition}{Proposition}
\newtheorem{corollary}{Corollary}
\newtheorem{lemma}{Lemma}

\theoremstyle{thmstyletwo}
\newtheorem{example}{Example}
\newtheorem{remark}{Remark}

\theoremstyle{thmstylethree}

\newtheorem{assumption}{Assumption}

\definecolor{blue}{rgb}{0,0,0.9}
\newcommand{\blue}[1]{\begin{color}{blue}#1\end{color}}
\definecolor{red}{rgb}{0.9,0,0}

\newcommand{\R}{\mathbb{R}}
\newcommand{\dist}{\operatorname{dist}}
\DeclarePairedDelimiter{\norm}{\lVert}{\rVert}
\DeclarePairedDelimiter{\abs}{\lvert}{\rvert}

\begin{document}

\title[Article Title]{Linear Convergence and Cycle Complexity of Safeguarded Almost Cyclic Two-Coordinate Descent under Quadratic Growth}

\author[1]{\fnm{Jongkyu} \sur{Lee}}\email{jklee2792@gmail.com}

\author*[1]{\fnm{Sangwoon} \sur{Yun}}\email{yswmathedu@skku.edu}

\affil*[1]{\orgdiv{Department of Mathematics Education}, \orgname{Sungkyunkwan University}, \orgaddress{\city{Seoul}, \postcode{03063}, \country{Republic of Korea}}}

\abstract{
	We analyze safeguarded almost cyclic two-coordinate descent for convex optimization with one linear equality constraint and bound constraints.
	Under Lipschitz continuity of the gradient, a compact level-set interior coordinate condition, and quadratic growth relative to the optimal solution set, we establish an explicit global linear convergence bound. 
	We distinguish cycles containing an inner step whose accepted stepsize equals the safeguarded cap and is strictly smaller than the other stepsize restrictions.
	Every cycle of this type decreases the objective by a uniform positive amount, and we bound their total number without using quadratic growth. 
	Every remaining cycle contracts the objective gap with a factor independent of the safeguard parameter when the smoothness and growth constants are fixed. 
	Combining these estimates removes the explicit exponential dimension factor arising from the uniform safeguarded-cap lower bound.
	We also obtain cycle complexity bounds, an explicit bound on the last safeguard-limited cycle, and finite length and R-linear convergence of the sequence of outer iterates.
	A convex quadratic example with nonunique minimizers illustrates the scope of the assumptions.}


\maketitle

\section{Introduction}\label{sec1}

We consider the singly constrained problem
\begin{equation}\label{eq:P}
	\min_{x\in\R^n} f(x)\quad\text{subject to}\quad e^\top x=b,
	\quad l_i\le x_i\le u_i\quad(i=1,\ldots,n),
\end{equation}
where $n\ge2$, $e$ is the all-ones vector, $f$ is convex with $L$-Lipschitz gradient on $\R^n$, and $-\infty\le l_i<u_i\le+\infty$.
This formulation includes simplex optimization and the dual problem for linear support vector machine (SVM). A general linear equality constraint $a^\top x=b$ with $a_i\ne0$ for all $i$ can be written as $e^\top y=b$ by the change of variables $y_i=a_i x_i$, with all constants defined for the transformed problem.

We study safeguarded almost cyclic two-coordinate descent (AC2CD) for \eqref{eq:P}.
At the beginning of each cycle, AC2CD selects a reference coordinate using distances to bounds and visits each other coordinate once.
Each pair update preserves the equality constraint.
An Armijo line search computes the stepsize, subject to a safeguarded cap that keeps the reference coordinate strictly between its bounds throughout the cycle.
Our analysis assumes that the initial level set is compact and that every point in this set has at least one coordinate strictly between its bounds.
We also impose the quadratic growth condition given in Assumption~\ref{ass:B2}.

Coordinate-descent guarantees depend on the selection rule and the constraint geometry \cite{Wright2015}.
Nesterov \cite{Nesterov2012} analyzes randomized coordinate descent, but an update to a single coordinate cannot preserve the equality constraint $e^\top x=b$.
Pair updates are used in sequential minimal optimization for SVM training \cite{Platt1998} and in two-coordinate methods for the double-sided simplex \cite{Beck2014}.
Tseng and Yun \cite{TsengYun} obtain linear convergence under an error bound with a Gauss--Southwell rule.
Ramesh et al. \cite{Ramesh2023} analyze greedy 2-coordinate updates through constrained steepest descent in the $1$-norm.
These methods use gradient information for coordinate selection, whereas AC2CD selects the reference coordinate using distances to bounds.
Randomized updates with linear coupling are analyzed in \cite{NecoaraPatrascu}.

Error bounds provide linear convergence results without strong convexity.
Luo and Tseng studied coordinate descent \cite{LuoTseng1992} and feasible descent methods \cite{LuoTseng}.
Wang and Lin \cite{WangLin} established global linear rates for feasible descent.
They also analyze cyclic coordinate descent with exact minimization on a Cartesian box.
Relations between quadratic growth and error bounds are developed in \cite{DrusLewis}, and first-order rates under relaxed strong convexity are studied in \cite{Necoara}.
Sufficient decrease and relative error also appear in the convergence analysis of \cite{AttouchBolteSvaiter2013}.

We establish an explicit global linear convergence bound for safeguarded AC2CD under Assumptions~\ref{ass:B1} and~\ref{ass:B2}.
Unlike the linear convergence analysis of \cite{Cristofari2019}, our analysis does not require strict convexity, twice continuous differentiability, or positive definiteness of the Hessian at the optimal solution.
The quadratic growth condition is formulated relative to the solution set and permits nonunique minimizers.
Under the quadratic growth condition in Assumption~\ref{ass:B2}, we strengthen the $O(1/k)$ objective convergence bound of \cite{Cristofari2022} to an explicit global linear bound.
The residual argument underlying this implication is standard.
The main additional ingredient is a quantitative separation of cycles according to the role of the safeguarded cap.

An inner step is \emph{safeguard-limited} when the cap is strictly smaller than both the feasible stepsize and the prescribed upper bound, and is accepted without backtracking; see \eqref{eq:sg-step}.
Under Assumption~\ref{ass:B1} alone, \cref{prop:sg-count} proves that each cycle containing such a step decreases the objective by at least $\vartheta_{\mathrm{sg}}>0$.
Thus, at most $N_{\mathrm{sg}}=\lfloor a_0/\vartheta_{\mathrm{sg}}\rfloor$ cycles are safeguard-limited, where $a_k:=f(x^k)-f^*$.
Under quadratic growth, \cref{thm:binding} proves that every other cycle satisfies
$$
	a_{k+1}\le\rho_{\mathrm{loc}}a_k,
	\qquad
	a_k\le a_0\rho_{\mathrm{loc}}^{(k-N_{\mathrm{sg}})_+}
	\quad\text{for all } k\ge0.
$$
For fixed smoothness constants $L^{\max}$ and $\hat L^{\max}$ and growth constant $\mu$, the factor $\rho_{\mathrm{loc}}\in(0,1)$ does not depend on the safeguard parameter $\epsilon$, the coordinate selection parameter $\tau$, or the level-set distances to bounds $D_{\min}$.
The resulting bound avoids the explicit exponential dimension factor associated with the uniform cap lower bound $A_l$ in \cite{Cristofari2022}.
This does not assert dimension-independent complexity, since the remaining problem constants may themselves depend on dimension.

\Cref{cor:binding-accuracy} bounds the number of cycles needed for a prescribed objective accuracy and gives an explicit threshold beyond which no cycle is safeguard-limited.
\Cref{cor:iterate-convergence} establishes finite length and R-linear convergence of the entire iterate sequence to a single minimizer, even when the solution set is not a singleton.
\Cref{ex:nonunique-quadratic} gives a convex quadratic problem satisfying all assumptions while failing strict convexity on the feasible set.

\Cref{sec:prelim} presents the algorithm, assumptions, illustrative example, and basic descent estimates.
\Cref{sec:relerr} bounds the number of safeguard-limited cycles and establishes residual estimates for the remaining cycles.
\Cref{sec:cost} derives linear convergence and cycle complexity bounds, as well as finite length and R-linear convergence of the iterate sequence.
\Cref{sec:conclusion} concludes the paper.

	\section{Preliminaries}\label{sec:prelim}

We introduce the notation, describe the algorithm, and state the assumptions and basic estimates used in the convergence analysis.

\subsection{Notation and pairwise smoothness}

Throughout the paper, $\mathcal F$ denotes the feasible set of \eqref{eq:P}, $\mathcal L^0:=\{x\in\mathcal F: f(x)\le f(x^0)\}$ the level set of the starting point, $X^*$ the optimal solution set, $f^*$ the optimal value, and $\Pi_{X^*}$ the Euclidean projection onto $X^*$.
For $j\in\{1,\dots,n\}$ we use the seminorm $\norm{x}_{\langle j\rangle}:=(\sum_{i\ne j}x_i^2)^{1/2}$ and recall from \cite{Cristofari2022} that, for all $x\in\R^n$,
$$
	\abs{x_i}\le\norm{x}_{\langle j\rangle}\ (i\ne j),
	\quad
	\textstyle\sum_{i\ne j}\abs{x_i}\le\sqrt{n-1}\,
	\norm{x}_{\langle j\rangle},
	\quad
	\norm{x}_{\langle j\rangle}\le\norm{x}.
$$
A feasible $x^*$ is stationary if and only if there is $\lambda^*\in\R$ with
$$
	\begin{cases}
		\, \nabla_i f(x^*) \ge 	\lambda^*, & \quad\text{if}~ ~ x_i^*=l_i,\\
		\, \nabla_i f(x^*) = 	\lambda^*, & \quad\text{if}~ ~ l_i<x_i^*<u_i,\\
		\, \nabla_i f(x^*) \le 	\lambda^*, & \quad\text{if}~ ~ x_i^*=u_i.
	\end{cases}
$$
For $i\ne j$, choose $L_{i,j}=L_{j,i}\in(0,2L]$ so that, for every $x\in\R^n$ and $s,t\in\R$,
$$
	\left|(e_i-e_j)^\top\bigl[\nabla f(x+t(e_i-e_j))-\nabla f(x+s(e_i-e_j))\bigr]\right|
	\le 
	L_{i,j}|t-s|.
$$
These are uniform Lipschitz constants for the directional derivatives along $e_i-e_j$, not merely estimates at the current iterate.
We also define $L^{\max}:=\max_{i,j}L_{i,j}$, $L_j:=\sum_iL_{i,j}$, and $\hat L^{\max}:=\max_jL_j$.
We take $L_{i,j}>0$ for $i\ne j$ and $L_{i,i}=0$.

\subsection{Algorithm and safeguarded line search}

Each outer iteration $k$ of \cref{alg:ac2cd} consists of $n$ inner iterations that generate $x^{k+1}$ from $x^k$.
We refer to this sequence of inner iterations as a cycle.
At the start of each cycle, the algorithm selects a reference coordinate.
The index of this coordinate is denoted by $j(k)$ and remains unchanged throughout the cycle.
Then, the algorithm visits the coordinates in a specific order determined by a permutation $(p_i^k)_{i=1}^n$.
At each inner iteration $i=1,\dots,n$, it computes
\begin{equation}\label{eq:difference_diff}
	g^{k,i}:=\nabla_{j(k)}f(z^{k,i})-\nabla_{p_i^k}f(z^{k,i}),
\end{equation}
and the direction $d^{k,i}:=g^{k,i}(e_{p_i^k}-e_{j(k)})$.
Here $z^{k,1}=x^k$ and $x^{k+1}=z^{k,n+1}$.
Define
$$
D_h(x):=\min\{x_h-l_h,u_h-x_h\},
\quad
D^k:=\max_h D_h(x^k).
$$
Given $\tau\in(0,1]$, the reference coordinate $j(k)$ is chosen to satisfy
\begin{equation}\label{eq:selection_rule}
	D_{j(k)}(x^k)\ge\tau D^k
\end{equation}
Each coordinate $h\ne j(k)$ is updated at most once per cycle, so
\begin{equation}\label{eq:onemove}
	p_i^k\ne j(k)
	\implies
	x^k_{p_i^k}=z^{k,i}_{p_i^k},
	\quad
	x^{k+1}_{p_i^k}=z^{k,i+1}_{p_i^k},
\end{equation}
where the first equality describes the coordinate value before its update, and the second describes its value after the update.

The stepsize is computed by the Armijo rule with parameters $\gamma,\delta\in(0,1)$.
Let $\epsilon\in(0,1)$ be the safeguard parameter and $A_u>0$ a prescribed upper bound on the stepsize.
For brevity, write $j=j(k)$, $p=p_i^k$, $g=g^{k,i}$, and $z=z^{k,i}$.
If $g=0$, the inner iteration leaves $z$ unchanged.
For $g\ne0$, the largest feasible stepsize along $d^{k,i}$ is
\begin{equation}\label{eq:abar}
	\bar\alpha^{k,i}:=
	\begin{cases}
		\min\{u_p-z_p,\;z_j-l_j\}/g, & g>0,\\[1mm]
		\min\{z_p-l_p,\;u_j-z_j\}/\abs{g}, & g<0.
	\end{cases}
\end{equation}
Following \cite[eq.~(35)]{Cristofari2022}, we define
\begin{equation}\label{eq:ahat}
	\hat\alpha^{k,i}:=
	\begin{cases}
		\bigl(z_j-l_j-\epsilon D_j(z)\bigr)/g, & g>0,\\[1mm]
		\bigl(u_j-z_j-\epsilon D_j(z)\bigr)/\abs{g}, & g<0,
	\end{cases}
\end{equation}
where $\epsilon\in(0,1)$ is the safeguard parameter introduced above.
The bound $\bar\alpha^{k,i}$ ensures feasibility of both coordinates, but allows coordinate $j$ to reach a bound.
Since coordinate $j$ participates in every subsequent pair update within the cycle, reaching a bound may prevent further updates that require movement of this coordinate beyond that bound.
The cap $\hat\alpha^{k,i}$ prevents this obstruction by keeping coordinate $j$ strictly between its bounds.
However, a step of size $\hat\alpha^{k,i}$ may move coordinate $p$ outside its bounds.
We therefore impose both restrictions by requiring $\alpha^{k,i}\le\min\{\bar\alpha^{k,i},\hat\alpha^{k,i}\}$.

When the bound of coordinate $j$ in the direction of movement is finite, this stepsize satisfies
$$
	D_j(z+\hat\alpha^{k,i}d^{k,i})=\epsilon D_j(z).
$$
If that bound is infinite, coordinate $j=j(k)$ imposes no stepsize restriction, and we set $\hat\alpha^{k,i}:=+\infty$.
Let us define
$$
A^{k,i}:=\min\{\hat\alpha^{k,i},A_u\}.
$$
We call $\hat\alpha^{k,i}$ the \emph{safeguarded cap}.
Then, the Armijo rule starts from
$$
\Delta^{k,i}:=\min\{\bar\alpha^{k,i},A^{k,i}\}
$$
and returns the accepted stepsize
$$
	\alpha^{k,i}=\delta^t\Delta^{k,i},
$$
where $t\ge0$ is the smallest integer satisfying
\begin{equation}\label{eq:armijo}
	f\bigl(z^{k,i}+\delta^t\Delta^{k,i}d^{k,i}\bigr)
	\le
	f\bigl(z^{k,i}\bigr)
	-\gamma\,\delta^t\Delta^{k,i}\bigl(g^{k,i}\bigr)^2.
\end{equation}
Here $\nabla f(z^{k,i})^\top d^{k,i}=-(g^{k,i})^2$.
The next inner iterate is $z^{k,i+1}=z^{k,i}+\alpha^{k,i}d^{k,i}$.

Since $\alpha^{k,i}\le\hat\alpha^{k,i}$, for $g>0$ and finite $l_j$, \eqref{eq:ahat} gives
$$
z_j-\alpha^{k,i}g-l_j
\ge z_j-\hat\alpha^{k,i}g-l_j
=\epsilon D_j(z).
$$
The distance of coordinate $j=j(k)$ to its upper bound does not decrease, since $u_j-(z_j-\alpha^{k,i}g)\ge u_j-z_j$.
The case $g<0$ with finite $u_j$ is analogous.
If the bound in the direction of movement is infinite and the opposite bound is finite, the distance to the opposite bound does not decrease.
If both bounds are infinite, $D_j$ remains infinite.
When $g=0$, the point $z$ remains unchanged.
In all cases, the distances to both bounds after the update are at least $\epsilon D_j(z)$.
Taking their minimum gives
\begin{equation}\label{eq:safeguard}
	D_{j(k)}\bigl(z^{k,i+1}\bigr)
	\ge
	\epsilon D_{j(k)}\bigl(z^{k,i}\bigr)
	\quad\text{for all }(k,i).
\end{equation}
Applying \eqref{eq:safeguard} recursively yields $D_{j(k)}(z^{k,i})\ge\epsilon^{i-1}D_{j(k)}(x^k)$.
If $D_{j(k)}(x^k)>0$, then $l_{j(k)}<z^{k,i}_{j(k)}<u_{j(k)}$ for every inner index $i$.

\begin{algorithm}[!htb]
	\caption{AC2CD with Armijo line search and safeguarded initial stepsize}
	\label{alg:ac2cd}
	\begin{algorithmic}[1]
		\State given a feasible $x^0$ and parameters $\tau\in(0,1]$, $\gamma,\delta\in(0,1)$, $\epsilon\in(0,1)$, $A_u>0$
		\For{$k=0,1,2,\dots$}
		\State choose $j(k)$ with $D_{j(k)}(x^k)\ge\tau D^k$ and set $z^{k,1}\gets x^k$
		\State choose a permutation $(p^k_1,\dots,p^k_n)$ of $\{1,\dots,n\}$
		\For{$i=1,\dots,n$}
		\State $g^{k,i}\gets\nabla_{j(k)}f(z^{k,i}) -\nabla_{p^k_i}f(z^{k,i})$
		\State $d^{k,i}\gets g^{k,i}\,(e_{p^k_i}-e_{j(k)})$
		\If{$p^k_i=j(k)$ \textbf{or} $g^{k,i}=0$}
		\State $z^{k,i+1}\gets z^{k,i}$
		\Else
		\State compute $\bar\alpha^{k,i}$ by \eqref{eq:abar} and $A^{k,i}=\min\{\hat\alpha^{k,i},A_u\}$ by \eqref{eq:ahat}
		\State $\Delta^{k,i}\gets\min\{\bar\alpha^{k,i},A^{k,i}\}$
		\State $\alpha^{k,i}\gets\delta^{t}\Delta^{k,i}$ with $t\ge0$ the smallest integer satisfying \eqref{eq:armijo}
		\State $z^{k,i+1}\gets z^{k,i}+\alpha^{k,i}d^{k,i}$
		\EndIf
		\EndFor
		\State $x^{k+1}\gets z^{k,n+1}$
		\EndFor
	\end{algorithmic}
\end{algorithm}

We introduce two assumptions that will be used in the subsequent analysis.

\begin{assumption}\label{ass:B1}
	$f$ is convex with $L$-Lipschitz gradient on $\R^n$.
	The set $\mathcal L^0$ is non-empty and compact.
	Every $x\in\mathcal L^0$ has at least one component $x_i\in(l_i,u_i)$.
\end{assumption}

\begin{assumption}[quadratic growth]\label{ass:B2}
	Let $\mathcal J\subseteq\{1,\dots,n\}$ satisfy $j(k)\in\mathcal J$ for all $k\ge0$.
	For $j\in\mathcal J$, define
	$\dist_{\langle j\rangle}(x,X^*):=\min_{x^*\in X^*}\norm{x-x^*}_{\langle j\rangle}$.
	There exists $\mu>0$ such that
	$$
	f(x)-f^*
	\ge
	\frac{\mu}{2}\,\dist_{\langle j\rangle}(x,X^*)^2
	$$
	for every $x\in\mathcal L^0$ and every $j\in\mathcal J$.
\end{assumption}

Since $\norm{\cdot}_{\langle j\rangle}\le\norm{\cdot}$, the Euclidean growth condition $f(x)-f^*\ge\frac{\mu}{2}\dist(x,X^*)^2$ on $\mathcal L^0$ implies \cref{ass:B2} with $\mathcal J=\{1,\dots,n\}$ and the same $\mu$.
The subsequent analysis uses the quadratic growth condition in terms of this seminorm.
When $j(k)=j$ for all $k$, the quadratic growth condition with respect to $\norm{\cdot}_{\langle j\rangle}$ may hold with a larger constant $\mu$ than the corresponding Euclidean condition.
\Cref{ass:B1} implies that $X^*$ is compact, which guarantees the existence of a minimizer in the definition of $\dist_{\langle j\rangle}$.
Thus, all main conclusions hold under the standard Euclidean quadratic growth condition.

The last condition in \cref{ass:B1} coincides with \cite[Assumption~1]{Cristofari2019}.
The global convergence analysis in that paper relies on this condition.
For example, this condition holds if some variable has bounds $l_i=-\infty$ and $u_i=+\infty$.
Our analysis does not require the strict convexity, twice continuous differentiability, or positive definiteness of the Hessian at the optimal solution imposed in \cite[Assumption~2]{Cristofari2019}.
The optimal solution need not be unique.

Under \cref{ass:B1}, we define the following two constants:
$$
	D_{\min}:=\min_{x\in\mathcal L^0} \max_h D_h(x) > 0,
	\quad
	G_{\max}:=\max_{x\in\mathcal L^0} \max_{h,h'}
	\abs{\nabla_hf(x)-\nabla_{h'}f(x)} < \infty.
$$
If some variable has bounds $l_i=-\infty$ and $u_i=+\infty$, then $D_{\min}=+\infty$, $D^k=+\infty$, and we interpret $G_{\max}/D_{\min}$ as zero.
Since $D^k=+\infty$, \eqref{eq:selection_rule} implies $l_{j(k)}=-\infty$ and $u_{j(k)}=+\infty$.
Thus, for $g^{k,i}\ne0$, we have $\hat\alpha^{k,i}=+\infty$ and $A^{k,i}=A_u$.
Otherwise, the function $x\mapsto\max_h D_h(x)$ is continuous and positive on $\mathcal L^0$ by the last condition in \cref{ass:B1}.
Compactness of $\mathcal L^0$ therefore implies $D_{\min}>0$.
In either case, the continuity of $\nabla f$ and compactness of $\mathcal L^0$ ensure that $G_{\max}<\infty$.

The following example shows that Assumptions~\ref{ass:B1} and~\ref{ass:B2} can hold without strict convexity or uniqueness of the minimizer.

\begin{example}[Quadratic growth without strict convexity]
	\label{ex:nonunique-quadratic}
	Consider
	$$
		\min\left\{f(x)=\tfrac12(x_1-x_2)^2:
		x_1+x_2+x_3=0,\quad -2\le x_i\le2,\quad i=1,2,3
		\right\}.
	$$
	The Hessian is
	$$
		\nabla^2f
		=
		\begin{pmatrix}
			1&-1&0\\-1&1&0\\0&0&0
		\end{pmatrix},
	$$
	with eigenvalues $2,0,0$. 
	Thus, $f$ is convex with globally $2$-Lipschitz gradient.
	Its optimal value is zero and
	$$
		X^*=\{(t,t,-2t):t\in[-1,1]\}.
	$$
	The objective is constant on this nontrivial solution segment, so it is not strictly convex even on the feasible set.
	For any feasible $x$, let $t=(x_1+x_2)/2=-x_3/2$ and let $y=(t,t,x_3)$.
		Then, $t\in[-1,1]$ and $y=(t,t,-2t)\in X^*$.
	Since $y\in X^*$ and
	$$
		x-y=\tfrac12(x_1-x_2)(1,-1,0)
	$$
	is orthogonal to the direction vector $(1,1,-2)$ of the optimal solution segment $X^*$, we have $y=\Pi_{X^*}(x)$.
	Consequently,
	$$
		f(x)-f^*=\tfrac12(x_1-x_2)^2=\dist(x,X^*)^2.
	$$
	Therefore, the Euclidean quadratic growth condition holds on the entire feasible set with $\mu=2$, which also implies \cref{ass:B2} for every reference coordinate.

	The feasible set is compact, and no feasible point can have all three coordinates at their bounds, since the sum of three numbers in $\{-2,2\}$ cannot be zero.
	Thus \cref{ass:B1} holds for every feasible starting point.
	For $x^0=(1/2,-1/2,0)$, the initial level set is
	$$
		\mathcal L^0=\{x\in[-2,2]^3:e^\top x=0,\ |x_1-x_2|\le1\}.
	$$
	Here, $D_h(x)=2-|x_h|$ and $D_{\min}=1$.
	Indeed, $\max_hD_h(x)<1$ would imply $|x_h|>1$ for all $h$.
	Then two coordinates have the same sign and their sum has magnitude greater than $2$, which the remaining coordinate cannot offset within its bounds.
	Equality is attained at $(1,1,-2)\in\mathcal L^0$.
	
	The gradient is $(d,-d,0)$, where $d=x_1-x_2$, so $G_{\max}=2$ on this level set.
	One may take $L_{1,2}=4$ and $L_{1,3}=L_{2,3}=1$, giving $L^{\max}=4$ and $\hat L^{\max}=5$.
	\qed
\end{example}

	\subsection{Stepsize bounds and basic estimates}
	
	We first recall the uniform lower bound on $A^{k,i}$ used in the earlier analysis and discuss its dimension dependence.
	We then state the stepsize and descent estimates used in our analysis.

\begin{remark}[Uniform cap bound in the earlier analysis]\label{rem:cap-bound}
	\leavevmode\par
	The selection rule and \eqref{eq:safeguard} give $D_{j(k)}(z^{k,i})\ge\epsilon^{i-1}\tau D_{\min}$.
	Since
	$$
	\hat\alpha^{k,i}\ge\frac{(1-\epsilon)D_{j(k)}(z^{k,i})}{|g^{k,i}|},
	$$
	the argument of \cite[Sec.~7.1]{Cristofari2022} yields, when $G_{\max}>0$ and $D_{\min}<+\infty$,
	\begin{equation}\label{def:A_l}
		A^{k,i}\ge A_l:=\min\{(1-\epsilon)\epsilon^{n-1}\tau D_{\min}/G_{\max},A_u\}>0.
	\end{equation}
	Set $A_l=A_u$ if $G_{\max}=0$ or $D_{\min}=+\infty$.
	The inequality $A^{k,i}\ge A_l$ does not imply $\alpha^{k,i}\ge A_l$, since feasibility restrictions or backtracking may yield a smaller accepted stepsize.
	The factor $\epsilon^{n-1}$ can produce an explicit exponential dimension dependence in rate bounds involving $A_l^{-1}$.
	Our subsequent analysis does not use $A_l$.
	This observation concerns the bound, not an assertion that the algorithm is exponentially slow.
	\qed
\end{remark}

We repeatedly use the following two results.
For each inner iteration with $g^{k,i}\ne0$, \cite[Lemma~1]{Cristofari2022} gives
\begin{equation}\label{eq:armijo-lb}
	\begin{aligned}
		\Delta^{k,i}\le\frac{2(1-\gamma)}{L_{p^k_i,j(k)}}
		\quad&\implies\quad \alpha^{k,i}=\Delta^{k,i},\\
		\Delta^{k,i}>\frac{2(1-\gamma)}{L_{p^k_i,j(k)}}
		\quad&\implies\quad \alpha^{k,i}\in
		\Bigl(\frac{2\delta(1-\gamma)}{L_{p^k_i,j(k)}},\,
		\Delta^{k,i}\Bigr].
	\end{aligned}
\end{equation}
Moreover, \cite[Proposition~3]{Cristofari2022} gives
\begin{equation}\label{eq:suffdec}
	f(x^k)-f(x^{k+1})
	\,\ge
	\frac{\gamma}{A_u}\,
	\norm{x^{k+1}-x^k}^2_{\langle j(k)\rangle}.
\end{equation}
Define
\begin{equation}\label{eq:def_M_1_M_loc}
	M_{\mathrm{loc}}
	:=
	\max\left\{\frac1{A_u},\frac{L^{\max}}{2\delta(1-\gamma)}\right\}.
\end{equation}
	
\section{Cyclewise estimate}\label{sec:relerr}
Write $a_k:=f(x^k)-f^*$, $s_k:=\norm{x^{k+1}-x^k}_{\langle j(k)\rangle}$, and $(t)_+:=\max\{t,0\}$.
We first bound the number of safeguard-limited cycles and then establish residual estimates for the remaining cycles. These estimates do not require quadratic growth.

\subsection{A finite bound on safeguard-limited cycles}
An inner iteration $(k,i)$ with $p_i^k\ne j(k)$ and $g^{k,i}\ne0$ is \emph{safeguard-limited} if
\begin{equation}\label{eq:sg-step}
	\alpha^{k,i}=\hat\alpha^{k,i}<\min\{\bar\alpha^{k,i},A_u\}.
\end{equation}
A cycle is safeguard-limited if it contains \blue{at least one} such inner iteration.
This definition requires the safeguarded cap to be accepted without backtracking and to be strictly smaller than the other restrictions $\bar\alpha^{k,i}$ and $A_u$.

Set $c_\epsilon:=(1-\epsilon)^2$ and
$$
	\vartheta_{\mathrm{sg}}:=\frac{\gamma c_\epsilon\tau^2D_{\min}^2}{A_u(1+c_\epsilon(n-2))},
	\qquad
	N_{\mathrm{sg}}:=\left\lfloor\frac{a_0}{\vartheta_{\mathrm{sg}}}\right\rfloor,
$$
where $\lfloor t\rfloor$ denotes the greatest integer less than or equal to $t$.
If $D_{\min}=+\infty$, set $\vartheta_{\mathrm{sg}}=+\infty$ and $N_{\mathrm{sg}}=0$.

\begin{proposition}[Safeguard-limited cycles]\label{prop:sg-count}
	Under \cref{ass:B1}, every safeguard-limited cycle satisfies
	\begin{equation}\label{eq:sg-decrease}
		a_k-a_{k+1}\ge
		\frac{\gamma c_\epsilon D_{j(k)}(x^k)^2}{A_u(1+c_\epsilon(n-2))}
		\ge\vartheta_{\mathrm{sg}}.
	\end{equation}
	At most $N_{\mathrm{sg}}$ cycles are safeguard-limited.
	If $D_{\min}=+\infty$, no such cycle exists.
\end{proposition}
\begin{proof}
	If $D_{\min}=+\infty$, the selected reference coordinate is unbounded on both sides, and its safeguarded cap is infinite.
	Hence, \eqref{eq:sg-step} cannot hold.
	Otherwise, fix a safeguard-limited cycle, set $j=j(k)$, $D=D_j(x^k)\ge\tau D_{\min}$, and $\xi_p=x_p^{k+1}-x_p^k$ for $p\ne j$.
	Let $i_0$ be the first safeguard-limited inner iteration, let $h=p_{i_0}^k$, and let $P$ be the set of nonreference coordinates visited before $i_0$.
	Define $B=\sum_{p\in P}|\xi_p|$.
	By \eqref{eq:onemove} and the equality constraint,
	$$
		\abs{z_j^{k,i_0}-x_j^k}
		=\bigg|-\sum_{p\ne j}(z_p^{k,i_0}-x_p^k)\bigg|
		=\bigg|\sum_{p\ne j}(z_p^{k,i_0}-x_p^k)\bigg|
		=\bigg|\sum_{p\in P}\xi_p\bigg|
		\le B.
	$$
	The selected coordinate has at least one finite bound, so $D_j$ is 1-Lipschitz in that coordinate, and $D_j(z^{k,i_0})\ge D_j(x^k)-\abs{z_j^{k,i_0}-x_j^k}\ge D-B$.
	Since the safeguarded cap is accepted, \eqref{eq:ahat} gives
	$$
	\begin{aligned}
		|\xi_h|
		&=\hat\alpha^{k,i_0}|g^{k,i_0}|\\
		&=
		\begin{cases}
			z_j^{k,i_0}-l_j-\epsilon D_j(z^{k,i_0}), & g^{k,i_0}>0,\\
			u_j-z_j^{k,i_0}-\epsilon D_j(z^{k,i_0}), & g^{k,i_0}<0,
		\end{cases}\\
		&\ge(1-\epsilon)D_j(z^{k,i_0})\\
		&\ge(1-\epsilon)(D-B).
	\end{aligned}
	$$
	Since $h\notin P$ and $|P|\le n-2$, the Cauchy--Schwarz inequality gives
	\begin{align*}
		D^2
		\le\left(B+\frac{|\xi_h|}{1-\epsilon}\right)^2
		\le\left(|P|+\frac1{c_\epsilon}\right)
		\left(\sum_{p\in P}\xi_p^2+\xi_h^2\right)
		\le\left(n-2+\frac1{c_\epsilon}\right)s_k^2.
	\end{align*}
	Combining this estimate with \eqref{eq:suffdec} and the definition of $s_k$ yields \eqref{eq:sg-decrease}.
	If $m_K$ counts such cycles among $k=0,\ldots,K-1$, then
	$$
		m_K\vartheta_{\mathrm{sg}}
		\le\sum_{k=0}^{K-1}(a_k-a_{k+1})=a_0-a_K\le a_0.
	$$
	Taking the integer part proves the count.
\end{proof}

\subsection{Pairwise gradient variation}
For $p\ne j(k)$, write $d_{p,j}:=e_p-e_j$ and $\phi_{p,j}(x):=d_{p,j}^{\top}\nabla f(x)=\nabla_pf(x)-\nabla_jf(x)$.
The next lemma uses convexity to bound the variation of $\phi_{p,j}$ along the direction $d_{r,j}$.

\begin{lemma}\label{lem:cross-pair}
	Let $f$ be convex with Lipschitz gradient.
	For all $p,r\ne j$, all $x\in\R^n$, and all $t\in\R$,
	\begin{equation}\label{eq:bound_phi_d}
		\abs{\phi_{p,j}(x+t d_{r,j})-\phi_{p,j}(x)}
		\le
		\sqrt{L_{p,j}L_{r,j}}\,\abs{t}.
	\end{equation}
	Consequently, whenever $x$ and $y$ satisfy $e^\top x=e^\top y$, we have
	\begin{equation}\label{eq:bounds_phi}
		\abs{\phi_{p,j}(x)-\phi_{p,j}(y)}
		\le \sqrt{L_{p,j}}\,\sum_{r\ne j}\sqrt{L_{r,j}}\,
		\abs{x_r-y_r}
		\le \sqrt{L_{p,j}L_j}\,\norm{x-y}_{\langle j\rangle}.
	\end{equation}
\end{lemma}

\begin{proof}
	Fix $x$ and $t$, and set $y:=x+t d_{r,j}$.
	Define $\psi(u):=f(u)-f(x)-\nabla f(x)^\top(u-x)$.
	Convexity gives $\psi(u)\ge0$ for all $u\in\R^n$.
	Moreover, $\psi(x)=0$ and $\nabla\psi(x)=0$.
	Since $\nabla\psi-\nabla f$ is constant, the directional derivatives of $\psi$ along $d_{q,j}$ have the same uniform directional smoothness constants $L_{q,j}$ as those of $f$.
	The one-dimensional descent inequality along $d_{r,j}$, started at $x$, gives
	\begin{equation}\label{eq:descent_ineq_x}
		\psi(y)
		\le\psi(x)+t\,d_{r,j}^\top\nabla\psi(x)+\frac{L_{r,j}}2t^2
		=\frac{L_{r,j}}2t^2.
	\end{equation}
	The same inequality along $d_{p,j}$, started at $y$, gives for every $\alpha\in\R$
	\begin{equation}\label{eq:descent_ineq_y}
		0\le\psi(y+\alpha d_{p,j})
		\le
		\psi(y)+\alpha\,d_{p,j}^\top\nabla\psi(y)+\frac{L_{p,j}}2\alpha^2.
	\end{equation}
	Choosing $\alpha=-d_{p,j}^\top\nabla\psi(y)/L_{p,j}$ in \eqref{eq:descent_ineq_y} and then applying \eqref{eq:descent_ineq_x} yields
	\begin{equation}\label{eq:d_nabla_psi_bounds}
		\bigl(d_{p,j}^\top\nabla\psi(y)\bigr)^2
		\le 2L_{p,j}\psi(y)
		\le L_{p,j}L_{r,j}t^2.
	\end{equation}
	Finally, by the definitions of $\psi$ and $\phi_{p,j}$, we have $d_{p,j}^\top\nabla\psi(y)=\phi_{p,j}(y)-\phi_{p,j}(x)$.
	Substituting this identity into \eqref{eq:d_nabla_psi_bounds} and taking square roots proves the first assertion.
	Since $e^{\top}(x-y)=0$, it follows that $x-y=\sum_{r\ne j}(x_r-y_r)d_{r,j}$.
	Applying the first assertion successively along the directions $d_{r,j}$ and using the triangle inequality gives the first inequality in \eqref{eq:bounds_phi}.
	The second inequality in \eqref{eq:bounds_phi} follows from the Cauchy--Schwarz inequality.
\end{proof}

For a fixed cycle $k$, set $j=j(k)$ and define, for every inner iteration
$i$ with $p_i^k\ne j$,
$$
\varrho^{k,i}
:=\nabla_{p_i^k}f(x^{k+1})-\nabla_jf(x^{k+1})+g^{k,i}
=\phi_{p_i^k,j}(x^{k+1})-\phi_{p_i^k,j}(z^{k,i}).
$$
The quantity $\varrho^{k,i}$ measures the change in the directional derivative along the fixed direction $d_{p_i^k,j}$ from $z^{k,i}$ to $x^{k+1}$.
The following lemma bounds the Euclidean norm of these changes in terms of the cycle displacement $s_k=\|x^{k+1}-x^k\|_{\langle j(k)\rangle}$.
\begin{lemma}\label{lem:drift-l2}
	Under convexity, every cycle satisfies
	$$
		\bigg(\,\sum_{i:\,p_i^k\ne j}\abs{\varrho^{k,i}}^2\bigg)^{1/2}
		\le
		L_j s_k
		\le
		\hat L^{\max}s_k.
	$$
\end{lemma}

\begin{proof}
	Fix a cycle $k$ and consider the inner iterations with $p_i^k\ne j(k)$
	in the order in which they occur.
	All sums below are taken over inner iterations with $p_i^k\ne j$.
	Set $\ell_i:=L_{p_i^k,j}$ and $\Delta_i:=x^{k+1}_{p_i^k}-x^k_{p_i^k}$.
	Since $x^{k+1}=z^{k,n+1}$, we can write $\varrho^{k,i}=\sum_{t=i}^{n} [\phi_{p_i^k,j}(z^{k,t+1})-\phi_{p_i^k,j}(z^{k,t})]$.
	For each $t$ with $p_t^k\ne j$, coordinate $p_t^k$ is updated only once during the cycle, so its change at inner iteration $t$ is $\Delta_t$.
	By the update rule, $z^{k,t+1}=z^{k,t}+\Delta_t d_{p_t^k,j}$.
	Then, applying \eqref{eq:bound_phi_d} with $x=z^{k,t}$, $p=p_i^k$, $r=p_t^k$, and coordinate displacement $\Delta_t$ yields $\abs{\phi_{p_i^k,j}(z^{k,t+1})-\phi_{p_i^k,j}(z^{k,t})} \le \sqrt{\ell_i\ell_t}\,\abs{\Delta_t}$.
	The term with $p_t^k=j$ is zero.
	Thus, the triangle inequality gives	$\abs{\varrho^{k,i}}\le\sqrt{\ell_i}
	\sum_{t=i:\,p_t^k\ne j}^{n}\sqrt{\ell_t}\,\abs{\Delta_t}$.
	Hence,
	$$
	\sum_i\abs{\varrho^{k,i}}^2
	\le \sum_i \ell_i\Bigl(\sum_{t\ge i}\ell_t\Bigr)
	\Bigl(\sum_{t\ge i}\Delta_t^2\Bigr)
	\le L_j\sum_t\Delta_t^2\sum_{i\le t}\ell_i
	\le L_j^2\sum_t\Delta_t^2
	=L_j^2s_k^2.
	$$
	where the first inequality follows from the Cauchy--Schwarz inequality, the second uses $\sum_{t\ge i}\ell_t\le L_j$ and an interchange of the summation order, and the third uses $\sum_{i\le t}\ell_i\le L_j$.
	Here $L_j=\sum_{r\ne j}L_{r,j}$, and the final equality follows from the definitions of $\Delta_t$ and $s_k$.
\end{proof}

\subsection{Residual bounds on the remaining cycles}
Fix a cycle, abbreviate $j=j(k)$, and set $\hat\lambda_k=\nabla_j f(x^{k+1})$.
We define the KKT residual components at $x^{k+1}$ by
\begin{equation}\label{eq:KKT_residual}
	V_h=\begin{cases}
		|\nabla_hf(x^{k+1})-\hat\lambda_k|,		&\quad l_h<x_h^{k+1}<u_h,\\
		(\hat\lambda_k-\nabla_hf(x^{k+1}))_+,	&\quad x_h^{k+1}=l_h,\\
		(\nabla_hf(x^{k+1})-\hat\lambda_k)_+,	&\quad x_h^{k+1}=u_h.
	\end{cases}
\end{equation}
Write $\|V\|_{2,j}=(\sum_{h\ne j}V_h^2)^{1/2}$.
Under \cref{ass:B1}, the selection rule \eqref{eq:selection_rule} and the safeguard inequality \eqref{eq:safeguard} ensure that the reference coordinate $j$ remains strictly between its bounds.
Since $\hat\lambda_k=\nabla_j f(x^{k+1})$, we have $V_j=0$.
For each $h\ne j$, let $i(h)$ be the unique inner iteration index satisfying $p_{i(h)}^k=h$.
For comparison with $V_h$, define $W_h$ by
$$
W_h:=
\begin{cases}
	|g^{k,i(h)}|,	 &\quad l_h<x_h^{k+1}<u_h,\\
	(g^{k,i(h)})_+,	 &\quad x_h^{k+1}=l_h,\\
	(-g^{k,i(h)})_+, &\quad x_h^{k+1}=u_h,
\end{cases}
$$
where $g^{k,i}$ is defined in \eqref{eq:difference_diff}.
As in the definition of $V_h$, the case is determined by whether
$x_h^{k+1}$ is interior, at its lower bound, or at its upper bound.
The gradient difference is instead evaluated at $z^{k,i(h)}$.

\begin{lemma}[Residual bound]\label{lem:nonlimited-residual}
	Under \cref{ass:B1}, every cycle that is not safeguard-limited satisfies
	$$
		\norm{V}_{2,j}\le(M_{\mathrm{loc}}+\hat L^{\max})s_k,
	$$
	where $M_{\mathrm{loc}}$ is defined in \eqref{eq:def_M_1_M_loc}.
\end{lemma}
\begin{proof}
	We first bound $\norm{W}_{2,j}$ and then estimate
		$\norm{V-W}_{2,j}$ to obtain the desired bound on $\norm{V}_{2,j}$.
	Fix $h\ne j$ and write $g=g^{k,i(h)}$, $\alpha=\alpha^{k,i(h)}$, $\bar\alpha=\bar\alpha^{k,i(h)}$, and $\xi_h=x_h^{k+1}-x_h^k$.
	If $g=0$, then $W_h=0$.
	If $g\ne0$ and $\bar\alpha=0$, coordinate $h$ is already at the bound in the direction of movement, because coordinate $j$ is interior.
	Thus $W_h=0$ by its definition.
	If $\bar\alpha>0$ and $\alpha=\bar\alpha$, coordinate $h$ reaches that bound, since the reference coordinate cannot reach a bound by \eqref{eq:safeguard}.
	Again $W_h=0$.
	
	It remains to consider $0<\alpha<\bar\alpha$.
	If backtracking occurs, \eqref{eq:armijo-lb} gives
	$\alpha>2\delta(1-\gamma)/L_{h,j}$.
	Since $|\xi_h|=\alpha|g|$, we obtain $W_h\le|g|\le M_{\mathrm{loc}}|\xi_h|$.
	If no backtracking occurs, $\alpha=\min\{\bar\alpha,\hat\alpha^{k,i(h)},A_u\}$.
	As $\alpha<\bar\alpha$ and the cycle is not safeguard-limited, we must have $\alpha=A_u$, including a possible tie with the safeguarded cap.
	Hence, $W_h\le M_{\mathrm{loc}}|\xi_h|$ also holds in this case.
	It follows that $\norm{W}_{2,j}\le M_{\mathrm{loc}}s_k$.
	
	We now estimate the difference between $V$ and $W$.
	The absolute-value and positive-part maps are 1-Lipschitz.
	Since $V_h$ and $W_h$ use the same bound status at $x^{k+1}$, their definitions imply
	$$
		|V_h-W_h|\le
		|\nabla_hf(x^{k+1})-\nabla_jf(x^{k+1})+g^{k,i(h)}|
		=|\varrho^{k,i(h)}|.
	$$
	By the triangle inequality and \cref{lem:drift-l2},
	$$
		\norm{V}_{2,j}\le\norm{W}_{2,j}+\norm{V-W}_{2,j}
		\le(M_{\mathrm{loc}}+\hat L^{\max})s_k,
	$$
	which completes the proof.
\end{proof}

The next lemma bounds the objective gap in terms of the KKT residual $V_h$ defined in \eqref{eq:KKT_residual} and the distance to an optimal solution $x^*$.
Recall that $a_k=f(x^k)-f^*$ and $\|V\|_{2,j}=(\sum_{h\ne j}V_h^2)^{1/2}$.
\begin{lemma}\label{lem:gap-euc}
	For every $x^*\in X^*$, $a_{k+1}\le\|V\|_{2,j}\|x^{k+1}-x^*\|_{\langle j\rangle}$.
\end{lemma}
\begin{proof}
	By convexity, $f(x^*)\ge f(x^{k+1})+\nabla f(x^{k+1})^\top(x^*-x^{k+1})$.
	Since $f(x^*)=f^*$, this gives $a_{k+1}\le\sum_{h=1}^n\nabla_hf(x^{k+1})(x_h^{k+1}-x_h^*)$.
	Both points $x^{k+1}$ and $x^*$ satisfy the equality constraint, so $\sum_{h=1}^n(x_h^{k+1}-x_h^*)=0$.
	Subtracting $\nabla_jf(x^{k+1})\sum_{h=1}^n(x_h^{k+1}-x_h^*)=0$ from the upper bound on $a_{k+1}$ yields
	$$
		a_{k+1}
		\le
		\sum_{h=1}^n[\nabla_hf(x^{k+1})-\nabla_jf(x^{k+1})] (x_h^{k+1}-x_h^*).
	$$
	If $x_h^{k+1}=l_h$, then $x_h^{k+1}-x_h^*\le0$ and
	$$
	\begin{aligned}
		[\nabla_hf(x^{k+1})-\nabla_jf(x^{k+1})](x_h^{k+1}-x_h^*)
		&\le[\nabla_jf(x^{k+1})-\nabla_hf(x^{k+1})]_+|x_h^{k+1}-x_h^*|\\
		&=V_h|x_h^{k+1}-x_h^*|.
	\end{aligned}
	$$
	The case $x_h^{k+1}=u_h$ follows analogously, using $x_h^{k+1}-x_h^*\ge0$.
	If $l_h<x_h^{k+1}<u_h$, the definition of $V_h$ gives $[\nabla_hf(x^{k+1})-\nabla_jf(x^{k+1})](x_h^{k+1}-x_h^*)\le V_h|x_h^{k+1}-x_h^*|$.
	The term with $h=j$ is zero, so the Cauchy--Schwarz inequality yields
	$$
		a_{k+1}
		\le\sum_{h\ne j}V_h|x_h^{k+1}-x_h^*|
		\le\|V\|_{2,j}\|x^{k+1}-x^*\|_{\langle j\rangle},
	$$
	which completes the proof.
\end{proof}

\section{Linear convergence and cycle complexity}\label{sec:cost}
We now combine the cyclewise estimates of \cref{sec:relerr} with quadratic growth to derive linear convergence and cycle complexity bounds.

Define
$$
	\beta_{\mathrm{loc}}:=\frac{2A_u(M_{\mathrm{loc}}+\hat L^{\max})^2}{\mu\gamma},
	\qquad
	\rho_{\mathrm{loc}}:=\frac{\beta_{\mathrm{loc}}}{1+\beta_{\mathrm{loc}}}\in(0,1).
$$
These constants do not use $A_l$.
For fixed $\mu$ and pairwise smoothness constants, the contraction factor $\rho_{\mathrm{loc}}$ is independent of $\epsilon$, $\tau$, $D_{\min}$, and $G_{\max}$.

\begin{theorem}\label{thm:binding}
	Let Assumptions~\ref{ass:B1} and~\ref{ass:B2} hold.
	Every cycle that is not safeguard-limited satisfies
	\begin{equation}\label{eq:nonlimited-contraction}
		a_{k+1}\le\rho_{\mathrm{loc}}a_k.
	\end{equation}
	Furthermore,
	\begin{equation}\label{eq:binding-rate}
		a_k\le a_0\rho_{\mathrm{loc}}^{(k-N_{\mathrm{sg}})_+}
		\qquad\text{for all } k\ge0.
	\end{equation}
	After the last safeguard-limited cycle, the objective gaps satisfy the Q-linear contraction inequality \eqref{eq:nonlimited-contraction} at every cycle.
\end{theorem}
\begin{proof}
	Fix a cycle that is not safeguard-limited and choose $x^*\in X^*$ attaining $\dist_{\langle j\rangle}(x^{k+1},X^*)$, where $j=j(k)$.
	By \cref{lem:gap-euc,lem:nonlimited-residual} and \cref{ass:B2},
	$$
	a_{k+1}\le(M_{\mathrm{loc}}+\hat L^{\max})s_k
	\sqrt{\frac{2a_{k+1}}\mu}.
	$$
	If $a_{k+1}=0$, the contraction is immediate.
	Otherwise, squaring and dividing by $a_{k+1}$, then applying \eqref{eq:suffdec}, gives
	$$
	a_{k+1}\le\frac{2(M_{\mathrm{loc}}+\hat L^{\max})^2}{\mu}s_k^2
	\le\beta_{\mathrm{loc}}(a_k-a_{k+1}).
	$$
	Rearranging proves \eqref{eq:nonlimited-contraction}.
	By \cref{prop:sg-count}, among the first $k$ cycles at least $(k-N_{\mathrm{sg}})_+$ are not safeguard-limited.
	Each such cycle contracts the gap by $\rho_{\mathrm{loc}}$, while every other cycle is nonincreasing by the Armijo rule.
	This proves \eqref{eq:binding-rate}.
	The last assertion follows from the finiteness of safeguard-limited cycles.
\end{proof}

The following corollary bounds the number of cycles needed to reach a prescribed objective accuracy and gives an explicit threshold beyond which no cycle is safeguard-limited.

\begin{corollary}\label{cor:binding-accuracy}
	Let Assumptions~\ref{ass:B1} and~\ref{ass:B2} hold, and suppose $a_0>0$.
	For every $\eta>0$,
	\begin{equation}\label{eq:binding-accuracy}
		k\ge N_{\mathrm{sg}}+(1+\beta_{\mathrm{loc}})
		\ln_+\!\Big(\frac{a_0}{\eta}\Big)
		\quad\textrm{implies~that}\quad a_k\le\eta,
	\end{equation}
	where $\ln_+(t):=\max\{0,\ln t\}$ for $t>0$.
	If $\vartheta_{\mathrm{sg}}<+\infty$, every cycle with
	\begin{equation}\label{eq:last-sg-threshold}
		k>N_{\mathrm{sg}}+(1+\beta_{\mathrm{loc}})
		\ln_+\frac{a_0}{\vartheta_{\mathrm{sg}}}
	\end{equation}
	is not safeguard-limited and satisfies \eqref{eq:nonlimited-contraction}.
	If $\vartheta_{\mathrm{sg}}=+\infty$, this contraction holds for every cycle.
\end{corollary}
\begin{proof}
	Since $\ln(1/\rho_{\mathrm{loc}})\ge(1+\beta_{\mathrm{loc}})^{-1}$, \eqref{eq:binding-rate} gives
	$$
		a_k
		\le a_0\exp\left(-\frac{(k-N_{\mathrm{sg}})_+}{1+\beta_{\mathrm{loc}}}\right),
	$$
	which implies \eqref{eq:binding-accuracy}.
	For finite $\vartheta_{\mathrm{sg}}$, \eqref{eq:last-sg-threshold} gives $a_k<\vartheta_{\mathrm{sg}}$.
	As $a_k-a_{k+1}\le a_k$, \cref{prop:sg-count} excludes a safeguard-limited cycle at $k$.
	The infinite case follows directly from that proposition.
\end{proof}

\begin{remark}[Explicit dimension dependence]\label{rem:dimension}
	When $D_{\min}<+\infty$, the definition of $N_{\mathrm{sg}}$ gives
	\begin{align*}
		N_{\mathrm{sg}}
		\le\frac{a_0}{\vartheta_{\mathrm{sg}}}
		&=\frac{a_0A_u(1+c_\epsilon(n-2))}
		{\gamma c_\epsilon\tau^2D_{\min}^2}\\
		&=\frac{a_0A_u}{\gamma\tau^2D_{\min}^2}
		\left(n-2+\frac1{c_\epsilon}\right)\\
		&=\frac{a_0A_u}{\gamma\tau^2D_{\min}^2}
		\left(n-2+\frac1{(1-\epsilon)^2}\right),
	\end{align*}
	where we substituted the definition of $\vartheta_{\mathrm{sg}}$ and used $c_\epsilon=(1-\epsilon)^2$.
	Moreover, since $L_{r,j}\le2L$ for $r\ne j$, we have $\hat L^{\max}\le2L(n-1)$.
	Thus, the explicit dimension dependence in these formulas is polynomial when the other constants are held fixed, and the exponential factor $\epsilon^{-(n-1)}$ arising from \eqref{def:A_l} is absent.
	This does not imply a uniform polynomial complexity bound for arbitrary dimension-dependent problem families, since $a_0$, $D_{\min}$, $\mu$, and $L$ may themselves vary with $n$.
	
	The bound \eqref{eq:binding-accuracy} counts cycles, each containing at most $n-1$ nontrivial pair updates.
	It does not bound the number of function evaluations in the Armijo searches.
	Moreover, $N_{\mathrm{sg}}$ bounds the total number of safeguard-limited cycles, not their last index.
	The latter is controlled by \eqref{eq:last-sg-threshold}.
	\qed
\end{remark}

\begin{corollary}[Finite length and R-linear iterate convergence]\label{cor:iterate-convergence}
	Under Assumptions~\ref{ass:B1} and~\ref{ass:B2},
	$$
	\sum_{k=0}^{\infty}\norm{x^{k+1}-x^k}<\infty,
	$$
	and $x^k$ converges to some $\bar x\in X^*$.
	For every integer $k\ge N_{\mathrm{sg}}$,
	\begin{equation}\label{eq:iterate-rate}
		\norm{x^k-\bar x}\le
		\frac{\sqrt{nA_ua_0/\gamma}}{1-\sqrt{\rho_{\mathrm{loc}}}}
		\rho_{\mathrm{loc}}^{(k-N_{\mathrm{sg}})/2}.
	\end{equation}
\end{corollary}
\begin{proof}
	For $v=x^{k+1}-x^k$, the equality constraint gives $v_j=-\sum_{h\ne j}v_h$, where $j=j(k)$.
	Hence, by the Cauchy--Schwarz inequality, $\norm{v}^2\le n\norm{v}_{\langle j\rangle}^2=ns_k^2$.
	By \eqref{eq:suffdec} and \eqref{eq:binding-rate},
	$$
		\norm{x^{k+1}-x^k}\le
		\sqrt{\frac{nA_u}{\gamma}(a_k-a_{k+1})}
		\le\sqrt{\frac{nA_ua_0}{\gamma}}
		\rho_{\mathrm{loc}}^{(k-N_{\mathrm{sg}})_+/2}.
	$$
	The right-hand side is summable since its initial part is finite and its tail is geometric.
	Thus, the sequence is Cauchy and converges to a feasible $\bar x$.
	Continuity of $f$ and $a_k\to0$ imply $\bar x\in X^*$.
	For $k\ge N_{\mathrm{sg}}$, summing the bound over all indices from $k$ onward yields \eqref{eq:iterate-rate}.
	If $a_0=0$, monotonicity gives $a_k=0$ for all $k$.
	By \eqref{eq:suffdec},
	$$
		0=a_k-a_{k+1}\ge\frac{\gamma}{A_u}s_k^2,
	$$
	so $s_k=0$.
	Thus $x_h^{k+1}=x_h^k$ for every $h\ne j$, and the equality constraint gives
	$$
		x_j^{k+1}-x_j^k
		=-\sum_{h\ne j}(x_h^{k+1}-x_h^k)=0.
	$$
	Hence $x^k=x^0\in X^*$ for all $k$, and the conclusions remain valid.	
\end{proof}

\section{Conclusion}\label{sec:conclusion}
We established an explicit global linear convergence bound for safeguarded AC2CD under convexity and quadratic growth relative to the solution set.
The analysis separates safeguard-limited cycles, whose total number is bounded by a uniform positive objective decrease, from the remaining cycles, which satisfy a uniform contraction.
The resulting bound avoids the explicit exponential dimension factor associated with a uniform lower bound on the safeguarded cap, while retaining dependence on the problem's smoothness, growth, and level-set geometry.
The same estimates yield cycle complexity bounds, an explicit threshold for the disappearance of safeguard-limited cycles, and finite length and R-linear convergence of the entire iterate sequence without uniqueness of the minimizer.
The convex quadratic example shows that the stated assumptions can hold without strict convexity or positive definiteness of the Hessian.

\section*{Declarations}

\begin{itemize}
\item Funding acknowledgement:
The work of J. Lee was supported by the National Research Foundation of Korea(NRF) grant funded by the Korea government(MSIT) (No. RS-2024-00447720).
The work of S. Yun was supported by NRF of Korea (No. RS-2022-NR069691) and by Institute of Information \& communications Technology Planning \& Evaluation(IITP) grant funded by the Korea government(MSIT)  (No. RS-2023-00229524).
\item Conflict of interest: There are no conflicts of interest to report.
\item Data availability: We do not analyse or generate any datasets, because our work proceeds
within a theoretical and mathematical approach
\end{itemize}

\begin{appendices}

%




\end{appendices}


\bibliography{references}

\end{document}